\documentclass[11pt,a4paper]{article}
\usepackage{amsmath,amssymb,amsthm,lineno}
\usepackage{color}
\usepackage{cite}
\usepackage{subfig}
\usepackage{float}
\usepackage{graphicx,tikz}
\usepackage{titling}
\usepackage[colorlinks=true,citecolor=black,linkcolor=black,urlcolor=black]{hyperref}
\hypersetup{colorlinks,%                % Set hyperlink colors
    linkcolor=blue, %
    anchorcolor=blue,
    citecolor=blue}
\newtheorem{theorem}{Theorem}

\newtheorem{lemma}{Lemma}
\newtheorem{remark}{Remark}

\theoremstyle{definition}

\newtheorem{claim}{Claim}%[section]

\newtheorem{case}{Case}%[section]
\newtheorem{scase}{Case}[case]

\newcounter{casegroup}

\tikzstyle{vertex}=[circle, draw, inner sep=0pt, minimum size=3pt]

\numberwithin{equation}{section} %%Number equations within sections
\allowdisplaybreaks  %%Allow display equations to break across pages

\begin{document}
\title
{\bf\Large Three-color Ramsey numbers for stars, matchings and the pendant triangle\thanks{Supported by the National Natural Science Foundation of China (Nos.~12301456, 12471334), the Support Program for Outstanding Young Talents in Shaanxi Universities (No. 202120009),  and the Doctoral Research Foundation of Yan'an University (No. YDBK2021-03).}
}

\date{}
\author{
\small Zhiwei Guo\thanks{Corresponding author.\newline
\small E-mail address: zhiweiguo@yau.edu.cn (Z.W. Guo),
\small xuezhangyau@163.com (X. Zhang).},\quad Xue Zhang\\[2mm]
\small School of Mathematics and Computer Science, Yan'an
\small University,\\
\small Yan'an, Shaanxi 716000, P.R.~China\\[0.3cm]}
\maketitle

\begin{abstract}
\noindent
For a positive integer $k$ and given graphs $G_1,G_2,\dots,G_k$, the $k$-color Ramsey number $R(G_1,G_2,\dots,G_k)$ is defined as the smallest integer $N$ such that every edge-coloring of the complete graph $K_N$ with $k$ colors contains a monochromatic copy of $G_i$ in color $i$ for some $i\in\{1,2,\dots,k\}$. Let $K_{1,t}$ denote the star of order $t+1$, $mK_2$ be a matching of size $m$, and $S_3^+$ denote the pendant triangle obtained by attaching an extra pendant edge to one vertex of a triangle. In this paper, we first prove that $R(K_{1,3}, mK_2, S_3^+) = 8$ for $m=2$ and $R(K_{1,3}, mK_2, S_3^+) = 2m+3$ for $m\ge 3$. For each integer $t\ge 2$, we prove that $R(K_{1,t},K_2,S_3^+)=2t+1$ and $R(K_{1,t},2K_2,S_3^+)=2t+2$. For general integers $t\ge 2$ and $m\ge 1$, we establish lower and upper bounds on $R(K_{1,t}, mK_2, S_3^+)$, i.e.,  $\max\{2m+t,2t+m\}\le R(K_{1,t},mK_2,S_3^+)\le 2m+2t-1$.
\medskip

\smallskip

\end{abstract}

\section{Introduction}
All graphs considered in this paper are finite, simple and undirected. For terminology and notation not defined here, we refer the reader to the book by Bondy and Murty \cite{Bondy}. Let $G=(V(G),E(G))$ be a graph, where $V(G)$ and $E(G)$ denote the vertex set and the edge set of $G$, respectively. We use $d(v)$ to denote the degree of a vertex $v$ in a graph $G$, which is the number of edges of $G$ incident with $v$. Let $N(v)$ be the set of neighbors of a vertex $v$ in $G$, and then $d(v)=|N(v)|$. The maximum and minimum degrees of a graph $G$ are denoted by $\Delta(G)$ and $\delta(G)$, respectively. We use $\overline{G}$ to define the complement of $G$. For any subset $X$ of $V(G)$, let $G[X]$ and $G-X$ denote the subgraphs induced by $X$ and $V(G)\setminus X$, respectively. For any subset $Y$ of $E(G)$, We use $G\setminus Y$ to denote the subgraph of $G$ obtained by removing all the edges of $Y$ from $G$. If $X=\{v\}$ and $Y=\{e\}$, we simply write $G-v$ and $G\setminus e$ for $G-\{v\}$ and $G\setminus\{e\}$, respectively. We denote by $P_n$, $C_n$ and $K_n$ the path of order $n$, the cycle of order $n$ and the complete graph of order $n$, respectively. We use $T$ to denote a triangle. Let $K_{1,t}$ denote the star graph with one central vertex and $t$ leaves, $mK_2$ be a matching consisting of $m$ disjoint edges, and $S_3^+$ denote  the pendant triangle obtained by attaching an extra pendant edge to one vertex of a triangle. We use $K_{s,t}$ to denote the complete bipartite graph whose two parts have sizes $s$ and $t$, respectively.

A $k$-edge-coloring of a graph $G$ is an assignment of $k$ colors $1,2,\dots,k$ to the edges of $G$. We call a vertex $u$ a red neighbour of $v$ if there is a red edge between $u$ and $v$. Similarly, we call $u$ a blue neighbour of $v$ if there is a blue edge between $u$ and $v$. We use $d_R(v),d_B(v)$ and $d_G(v)$ to denote the red degree, the blue degree and the green degree of a vertex $v$, namely the number of red edges, blue edges and green edges incident with $v$, respectively. Let $G_R,G_B$ and $G_G$ be the subgraphs induced by all red edges, all blue edges and all green edges, respectively.

For a positive integer $k$ and given graphs $G_1,G_2,\dots,G_k$, the $k$-color Ramsey number $R(G_1,G_2,\dots,G_k)$ is defined as the smallest integer $N$ such that every edge-coloring of the complete graph $K_N$ with $k$ colors contains a monochromatic copy of $G_i$ in color $i$ for some $i\in\{1,2,\dots,k\}$. Given an edge-coloring of a graph $G$, the notation $G \not\to (G_1,G_2,\dots,G_k)$ means that the edge-coloring of $G$ contains no monochromatic copy of $G_i$ in color $i$ for any color $i\in\{1,2,\dots,k\}$. If $G$ has no subgraph isomorphic to $F$, we say that $G$ is $F$-free.

The problem of determining Ramsey numbers is known to be NP-hard \cite{Burr}. Ramsey \cite{Ramsey} established the fundamental Ramsey theorem, which guarantees that any edge-coloring of a sufficiently large complete graph contains a monochromatic complete subgraph. Erd\H{o}s and Szekeres \cite{ErdosSzekeres} proved that  $R(k,k)\le 4^k$. Radziszowski \cite{Radziszowski} collected known results on small two-color Ramsey numbers. Exact values of the classical Ramsey numbers for complete graphs are scarce, and only bounds are known for most cases. Subsequent research has extended the focus from complete graphs to various sparse graphs. Up to now, many exact results for the two-color Ramsey numbers of basic sparse graphs such as paths and cycles have been obtained (see \cite{Rosta,FaudreeSchelp,FaudreeLawrence,GerencersGyarfas}). Extensive investigations on typical sparse graphs including matchings, stars, trees and book graphs have also produced many exact values and improved bounds (see \cite{BurrRoberts,GuoVolkmann,CockayneLorimer,Parsons,RadziszowskiXia,Lawrence,LinPeng}).

Compared with two-color Ramsey numbers, the known exact results for three-color Ramsey numbers are even scarcer, and most results can only provide upper and lower bounds. Maherani et al. \cite{Maherani} proved that $R(P_3,P_m,P_n)=m+\left\lfloor \frac{n}{2} \right\rfloor-1$ for $m\ge n$ provided that  $(m,n)\neq(3,3),(3,4)$. He, Li and Dong \cite{HeLiDong} used generalized Paley graphs and computer search to obtain lower bounds on $R(K_n-e,K_n-e,K_n-e)$ for $n=6,7,8,9$. Boza \cite{Boza} improved the upper bounds on three-color Ramsey numbers for classical complete graphs, showing $R(4,4,4)\le 229$ and $R(3,4,5)\le 157$. Zhang et al. \cite{ZhangChenCheng} proved that $R(C_4,C_4,K_{1,n})\le n+\left\lceil \sqrt{4n+5} \right\rceil+3$ and showed that the bound is tight for some $n$. Liu and Zhang \cite{LiuZhang} computed exact values for several small parameters via computer constructions. Zhang et al. \cite{ZhangZhangChen} proved that $R(C_4,K_{1,m},P_n)\le m+n-1+\left\lceil \sqrt{m+n-2} \right\rceil$ for all $m,n\ge 2$. Cheng and Guo \cite{Cheng} showed that $R(P_3,mK_2,S_3^+)=2m+2$, and that  $2m+2t-3 \le R(P_t,mK_2,S_3^+) \le 2m+2t-2\ (t\ge 5, m\ge 2)$.

Since $K_{1,2}$ is isomorphic to $P_3$, the known result that $R(P_3,mK_2,S_3^+)=2m+2$ implies $R(K_{1,2},mK_2,S_3^+)=2m+2$ for all integers $m\ge 2$. In this paper, motivated by the above analysis, we consider three-color Ramsey numbers for stars, matchings and the pendant triangle. We derive the exact values of $R(K_{1,t},K_2,S_3^+)$ and $R(K_{1,t},2K_2,S_3^+)$, establish tight lower and upper bounds on $R(K_{1,t},mK_2,S_3^+)$ for all integers $t\ge 2$ and $m\ge 1$.

\section{Main results}

In this section, we will introduce our main results on three-color Ramsey numbers involving stars, matchings and the pendant triangle. We begin by deriving $R(K_{1,3},mK_2,S_3^+)$, stated in Theorem \ref{thm:1.1}.

\begin{theorem}\label{thm:1.1}
For each integer $m\ge 2$, we have
\[
R(K_{1,3},mK_2,S_3^+)=
\begin{cases}
8, & m=2,\\
2m+3, & m\ge 3.
\end{cases}
\]
\end{theorem}

Next, we consider the exact values of $R(K_{1,t},mK_2,S_3^+)$ for $m=1$ and $m=2$, given in Theorems \ref{thm:1.2}.

\begin{theorem}\label{thm:1.2}
For each integer $t\ge 2$, we have
\[
R(K_{1,t},mK_2,S_3^+)=
\begin{cases}
2t+1, & m=1,\\
2t+2, & m=2.
\end{cases}
\]
\end{theorem}

Lastly, we establish lower and upper bounds on $R(K_{1,t},mK_2,S_3^+)$ for general integers $t$ and $m$, stated in Theorem \ref{thm:1.3}.

\begin{theorem}\label{thm:1.3}
For each pair of integers $t\ge 2$ and $m\ge 1$, we have
\[
\max\{2m+t,2t+m\}\le R(K_{1,t},mK_2,S_3^+)\le 2m+2t-1.
\]
\end{theorem}

\begin{remark}\label{remark1}
From Theorem \ref{thm:1.1}, $R(K_{1,3},2K_2,S_3^+)=8$ for $m=2$, and $R(K_{1,3},mK_2,S_3^+)=2m+3$ for $m\ge 3$, implying that this lower bound on $R(K_{1,t},mK_2,S_3^+)$ is tight for $t=3$, $m\ge 2$. From Theorem \ref{thm:1.2}, $R(K_{1,t},mK_2,S_3^+)=2t+1$ for $m=1$, implying that this lower and upper bounds on $R(K_{1,t},mK_2,S_3^+)$ are tight for $t\ge 2$, $m=1$. From Theorem \ref{thm:1.2}, $R(K_{1,t},2K_2,S_3^+)=2t+2$ for $m=2$, implying that this lower bound on $R(K_{1,t},mK_2,S_3^+)$ is tight for $t\ge 2$, $m=2$.
\end{remark}

\section{Preliminaries}

In this section, we list some lemmas that will be used in the subsequent proofs of our main results. All graphs discussed in this paper admit a $3$-edge-coloring using red, green and blue. Unless otherwise specified, red edges are used for stars, green edges are used for matchings, and blue edges are used for copies of $S_3^+$.

In 2026, Cheng and Guo \cite{Cheng} proved the following two lemmas.

\begin{lemma}[Cheng and Guo \cite{Cheng}]\label{lem:2.1}
$R(P_3,S_3^+)=5$.
\end{lemma}

\begin{lemma}[Cheng and  Guo \cite{Cheng}]\label{lem:2.2}
For each pair of integers $k \ge 3$ and $m \ge 1$, we have
\[
R(G_1, mK_2, G_3, \dots, G_k) \le 2m + R(G_1, G_3, \dots, G_k) - 2.
\]
\end{lemma}

We know that Mantel's theorem is the earliest result in extremal graph theory. This extremal problem on the maximum size of a triangle-free graph was originally posed by Mantel \cite{Mantel} in 1907, and its statement and proof can be found in \cite{Bollobas}.

\begin{lemma}[Mantel's theorem \cite{Bollobas}]\label{lem:2.3}
If $G$ is a graph of order $n$ that does not contain a triangle, then $|E(G)| \le \lfloor \frac{n^2}{4} \rfloor$.
\end{lemma}

We next establish two crucial lemmas, which play an important role in the proofs of our main results. Lemma \ref{lem:2.4} is used in the proofs of all the subsequent theorems.
\begin{lemma}\label{lem:2.4}
For each integer $t\ge 2$, we have $R(K_{1,t},S_3^+)=2t+1$.
\end{lemma}

\begin{proof}
We divide the proof into two cases.
\begin{case}\label{0:case1a}
$t=2$.
\end{case}

Since $K_{1,2}$ is isomorphic to $P_3$, we have $R(K_{1,2},S_3^+)=R(P_3,S_3^+)$. By Lemma \ref{lem:2.1}, we deduce that $R(K_{1,2},S_3^+)=5$.

\begin{case}\label{0:case2a}
$t\ge 3$.
\end{case}

We first prove that $R(K_{1,t},S_3^+)\ge 2t+1$ for each integer $t\ge 3$. We construct a red-blue edge-coloring of $K_{2t}$ such that $K_{2t}\nrightarrow (K_{1,t},S_3^+)$ (See Figure \ref{figure1.1a}). We partition $V(K_{2t})$ into $A = \{a_1,a_2, \dots, a_t\}$ and $B = \{b_1,b_2, \dots, b_t\}$. Let all edges within $K_{2t}[A]$ and  $K_{2t}[B]$ be colored red, and let all edges between $A$ and $B$ be colored blue. Since the red-edge induced subgraph $G_R$ is isomorphic to $2K_t$, $G_R$ is $K_{1,t}$-free. Since the blue-edge induced subgraph $G_B$ is isomorphic to $K_{t,t}$, $G_B$ is triangle-free and hence $S_3^+$-free. This shows that the constructed red-blue coloring yields $K_{2t}\nrightarrow (K_{1,t},S_3^+)$. It follows that $R(K_{1,t},S_3^+)\ge 2t+1$ for each integer $t\ge 3$.

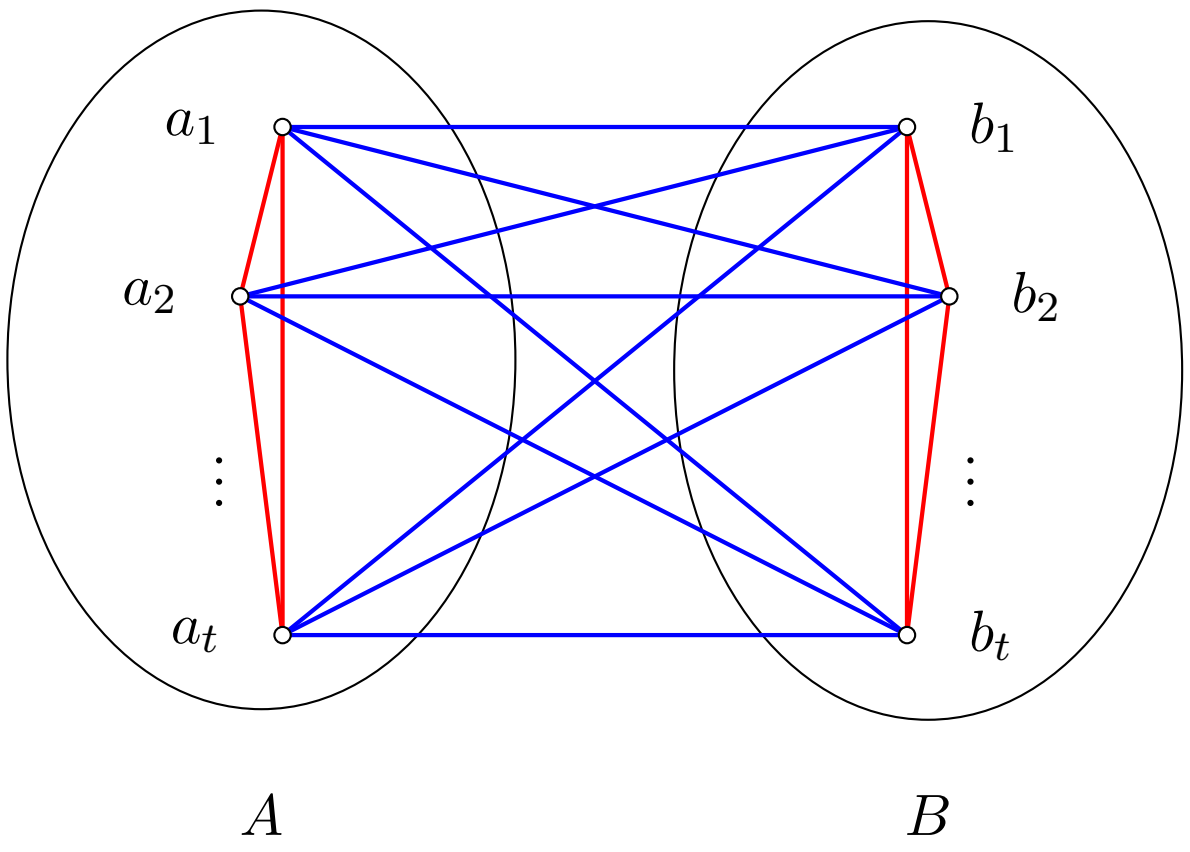
\begin{figure}[htbp]
\begin{center}
\begin{tikzpicture}[scale=0.7,auto,swap]
\tikzstyle{whitevertex}=[circle,draw=black,fill=white,scale=0.32,inner sep=0pt]
\coordinate (a1) at (-4.2, 5.2);
\coordinate (a2) at (-4.6, 3.6);
\coordinate (at) at (-4.2, 0.4);
\coordinate (b1) at (1.7, 5.2);
\coordinate (b2) at (2.1, 3.6);
\coordinate (bt) at (1.7, 0.4);
\node[label=left: $a_1$] at (-4.4, 5.2) {};
\node[label=left: $a_2$] at (-4.8, 3.6) {};
\node at (-4.8, 2.0) {$\vdots$};
\node[label=left: $a_t$] at (-4.4, 0.4) {};
\node[label=right: $b_1$] at (1.9, 5.2) {};
\node[label=right: $b_2$] at (2.3, 3.6) {};
\node at (2.3, 2.0) {$\vdots$};
\node[label=right: $b_t$] at (1.9, 0.4) {};
\node at (-4.4, -1.3) {$A$};
\node at (1.9, -1.3) {$B$};
\draw (-4.4, 3.0) ellipse (2.4 and 3.3);
\draw (1.9, 2.9) ellipse (2.4 and 3.3);
\draw[red, thick] (a1)--(a2);
\draw[red, thick] (a1)--(at);
\draw[red, thick] (a2)--(at);
\draw[red, thick] (b1)--(b2);
\draw[red, thick] (b1)--(bt);
\draw[red, thick] (b2)--(bt);
\draw[blue, thick] (a1)--(b1);
\draw[blue, thick] (a1)--(b2);
\draw[blue, thick] (a1)--(bt);
\draw[blue, thick] (a2)--(b1);
\draw[blue, thick] (a2)--(b2);
\draw[blue, thick] (a2)--(bt);
\draw[blue, thick] (at)--(b1);
\draw[blue, thick] (at)--(b2);
\draw[blue, thick] (at)--(bt);
\fill[white] (a1) circle (2.2pt);
\draw[black, thin] (a1) circle (2.2pt);
\fill[white] (a2) circle (2.2pt);
\draw[black, thin] (a2) circle (2.2pt);
\fill[white] (at) circle (2.2pt);
\draw[black, thin] (at) circle (2.2pt);
\fill[white] (b1) circle (2.2pt);
\draw[black, thin] (b1) circle (2.2pt);
\fill[white] (b2) circle (2.2pt);
\draw[black, thin] (b2) circle (2.2pt);
\fill[white] (bt) circle (2.2pt);
\draw[black, thin] (bt) circle (2.2pt);
\end{tikzpicture}
\caption{The graph illustrating $K_{2t} \nrightarrow (K_{1,t}, S_3^+)$.}
\label{figure1.1a}
\end{center}
\end{figure}

We next prove that $R(K_{1,t},S_3^+)\le 2t+1$ for each integer $t\ge 3$. We consider an arbitrary red-blue edge-coloring of $K_{2t+1}$. Suppose that  this coloring contains no red $K_{1,t}$ or blue triangle $T$. It follows that  $d_R(v) \le t - 1$ for each vertex $v$. Since each vertex of $K_{2t+1}$ has total degree $2t$, its blue degree satisfies $d_B(v) = 2t - d_R(v) \ge 2t - (t - 1) = t + 1$. Thus, the minimum degree of $G_B$ satisfies $\delta(G_B) \ge t + 1$. Also, $|V(G_B)| = 2t + 1$. We have $\sum_{v\in V(G_B)} d_B(v)=2|E(G_B)|\ge |V(G_B)|\delta(G_B)$. Thus, we deduce that  $|E(G_B)|\ge \frac{1}{2}|V(G_B)| \cdot \delta(G_B)\ \ge \frac{1}{2}(2t + 1)(t + 1) = t^2 + \frac{3}{2}t + \frac{1}{2}$. By Lemma \ref{lem:2.3}, we have $|E(G_B)| \le \lfloor \frac{(2t+1)^2}{4} \rfloor = t^2 + t$. For $t \ge 3$, we have $t^2 + \frac{3}{2}t + \frac{1}{2} > t^2 + t$, a contradiction. Therefore, every red-blue edge-coloring of $K_{2t+1}$ contains a red $K_{1,t}$ or a blue triangle $T$.

If a given red-blue edge-coloring of $K_{2t+1}$ contains no red $K_{1,t}$, then the red-blue edge-coloring of $K_{2t+1}$ must contain a blue triangle $T$. Since $t\ge 3$, we have $\delta(G_B)\ge t+1\ge 4$. Let $u \in V(T)$. We note that the two blue neighbors of $u$ in $T$ are exactly the other two vertices of $T$. Hence, $u$ has at least $4-2=2$ blue neighbors outside $V(T)$, so there exists a vertex $x\in N_B(u)\setminus V(T)$. Then $ux$ is a blue edge intersecting $T$ only at $u$. Therefore, $T\cup \{ux\}$ forms a blue copy of $S_3^+$. It follows that $R(K_{1,t},S_3^+)\le 2t+1$ for each integer $t\ge 3$. We conclude that $R(K_{1,t},S_3^+)=2t+1$ for each integer $t\ge 3$. Combining this with Case 1, we obtain the lemma.
\end{proof}

Lemma \ref{lem:2.5} is needed only in the proof of Theorem \ref{thm:1.1}.
\stepcounter{casegroup}
\setcounter{case}{0}
\begin{lemma}\label{lem:2.5}
For any red-blue edge-coloring of $K_5$, if the coloring contains neither a red $K_{1,3}$ nor a blue $S_3^+$, then the red-edge induced subgraph $G_R$ is isomorphic to either $C_5$ or $K_2 \cup K_3$.
\end{lemma}

\begin{proof}
Since this coloring of $K_5$ contains no red $K_{1,3}$, the maximum degree of the red-edge induced subgraph is $\Delta(G_R) \le 2$. Thus, every connected component of $G_R$ is either a cycle or a path. We divide the remaining part of the proof into four cases that might occur.

\begin{case}\label{1:case1a}
$G_R \cong C_5$.
\end{case}
The blue induced subgraph $G_B \cong C_5$. Since $C_5$ contains no triangle, it contains no blue $S_3^+$.

\begin{case}\label{1:case2a}
$G_R$ contains $C_4$.
\end{case}
Since we consider the complete graph $K_5$, there  must exist an isolated vertex $w$ such that $G_R = C_4 \cup \{w\}$. We know that the edges between $w$ and all vertices of the $C_4$ are blue, and the diagonals of the $C_4$ are also blue. We take a blue diagonal, which together with $w$ forms a blue triangle. Adding an extra blue pendant edge to this triangle yields a blue $S_3^+$, a contradiction.

\begin{case}\label{1:case3a}
$G_R$ contains $K_3$.
\end{case}

Since we consider the complete graph $K_5$, $G_R$ is isomorphic to either $K_3\cup 2K_1$ or $K_3\cup K_2$. We consider these two possibilities separately.

\begin{scase}\label{1:scase3.1a}
$G_R \cong K_3 \cup 2K_1$.
\end{scase}

The two isolated vertices are connected by a blue edge and both have blue edges to the vertices of $K_3$, which yields a blue $S_3^+$, a contradiction.

\begin{scase}\label{1:scase3.2a}
$G_R \cong K_3 \cup K_2$.
\end{scase}

The blue induced subgraph $G_B \cong K_{2,3}$. Since a complete bipartite graph contains no odd cycles, it is triangle-free and hence contains no blue $S_3^+$.

\begin{case}\label{1:case4a}
$G_R$ is a forest.
\end{case}
In this case, we observe that $G_R$ has at most 4 edges, so we obtain that the blue induced subgraph $G_B$ has at least $6$ edges. If $G_B$ contains no triangle, by Lemma \ref{lem:2.3}, we have $|E(G_B)| \le \lfloor \frac{5^2}{4} \rfloor = 6$. Thus we get  $|E(G_B)| = 6$ and $G_B \cong K_{2,3}$. However, we know that the complement of $K_{2,3}$ is $K_2 \cup K_3$, which contains cycles and this contradicts the fact that $G_R$ is a forest. Therefore, we conclude that $G_B$ must contain a blue triangle $T$. If none of the vertices outside $T$ is connected to $T$ by a blue edge, then each vertex outside $T$ must be connected to all $3$ vertices of $T$ by red edges. This would make their red degree at least $3$, contradicting $\Delta(G_R) \le 2$. Hence, we find that there must be a blue edge pendant to $T$, forming a blue $S_3^+$, a contradiction.

In conclusion, the only valid configurations for $G_R$ are $C_5$ or $K_2 \cup K_3$.
\end{proof}

\section{Proofs of the main results}\label{sect3}

\stepcounter{casegroup}
\setcounter{case}{0}
\noindent \textbf{Proof of Theorem \ref{thm:1.1}.}
We divide the proof into two cases.

\begin{case}\label{2:case1a}
$m=2$.
\end{case}

We first prove that $R(K_{1,3},2K_2,S_3^+)\ge 8$. We construct a red-blue-green edge-coloring of $K_7$ such that $K_7 \nrightarrow (K_{1,3},2K_2,S_3^+)$. We partition $V(K_7)$ into three disjoint subsets $A,B,W$ such that $|A|=|B|=3$ and $W=V(K_7)\setminus(A\cup B)$. Let all edges within $K_7[A]$ and $K_7[B]$ be colored red, and let all edges between $A$ and $B$ be colored blue. Since each vertex in $A$ and $B$ has red degree $2$, the red-edge induced subgraph $G_R$ is $K_{1,3}$-free.  The blue-edge induced subgraph $G_B$ is isomorphic to $K_{3,3}$, which is triangle-free and hence $S_3^+$-free. Finally, let all edges incident to $W$ be colored green. The green-edge induced subgraph $G_G$ is a star with center $w\in W$, so its maximum matching size is $1$, and hence $G_G$ is $2K_2$-free. This shows that the constructed red-blue-green coloring yields $K_7 \nrightarrow (K_{1,3},2K_2,S_3^+)$. It follows that $R(K_{1,3},2K_2,S_3^+)\ge 8$.

We next prove that $R(K_{1,3},2K_2,S_3^+)\le 8$. We consider an arbitrary red-blue-green edge-coloring of $K_8$. We assume that this coloring contains no green $2K_2$. Then the maximum matching of the green subgraph is at most $1$, meaning all green edges share a common vertex. Otherwise, we would obtain two disjoint green edges forming a green copy of $2K_2$. We divide the remaining part of the proof into two cases that might occur.

\begin{scase}\label{2:scase1.1a}
There are no green edges.
\end{scase}

All edges of $K_8$ are colored red or blue. By Lemma \ref{lem:2.4}, we have $R(K_{1,3}, S_3^+) = 7$, hence any red-blue coloring of $K_7$ contains a red copy of $K_{1,3}$ or a blue copy of $S_3^+$. Since $K_8$ contains $K_7$ as a subgraph, $K_8$ must contain a red copy of $K_{1,3}$ or a blue copy of $S_3^+$.

\begin{scase}\label{2:scase1.2a}
There exists at least one green edge.
\end{scase}

All green edges are incident to a common vertex $x$. Let $H = V \setminus \{x\}$, so $|H| = 7$. All edges within $H$ are colored red or blue. By $R(K_{1,3}, S_3^+) = 7$, $K[H]$ contains a red copy of $K_{1,3}$ or a blue copy of $S_3^+$.

It follows that $R(K_{1,3}, 2K_2, S_3^+) \le 8$. We conclude that $R(K_{1,3}, 2K_2, S_3^+) = 8$.

\begin{case}\label{2:case2a}
$m\ge 3$.
\end{case}

\begin{figure}[htbp]
\begin{center}
\begin{tikzpicture}[scale=0.7,font=\small]
\tikzset{whitevertex/.style={circle,draw,inner sep=1.2pt}}
\node[whitevertex] (s1) at (-4.4, 4.7) {};
\node[left] at (-4.6, 4.7) {$s_1$};
\node[whitevertex] (s2) at (-4.8, 3.6) {};
\node[left] at (-5.0, 3.6) {$s_2$};
\node[whitevertex] (s3) at (-4.4, 2.5) {};
\node[left] at (-4.6, 2.5) {$s_3$};
\node[whitevertex] (b1) at (1.90, 5.60) {};
\node[right] at (2.1, 5.60) {$b_1$};
\node[whitevertex] (b2) at (2.7, 5.15) {};
\node[right] at (2.9, 5.15) {$b_2$};
\node[whitevertex] (b3) at (3.20, 4.22) {};
\node[right] at (3.4, 4.22) {$b_3$};
\node at (3.20, 3.40) {$\vdots$};
\node[whitevertex] (bk2) at (2.50, 2.52) {};
\node[right] at (2.7, 2.52) {$b_{2m-2}$};
\node[whitevertex] (bk1) at (1.60, 1.76) {};
\node[right] at (1.8, 1.76) {$b_{2m-1}$};
\draw[red, thick] (s1)--(s2);
\draw[red, thick] (s1)--(s3);
\draw[red, thick] (s2)--(s3);
\draw[green, thick] (b1)--(b2);
\draw[green, thick] (b1)--(b3);
\draw[green, thick] (b1)--(bk2);
\draw[green, thick] (b1)--(bk1);
\draw[green, thick] (b2)--(b3);
\draw[green, thick] (b2)--(bk2);
\draw[green, thick] (b2)--(bk1);
\draw[green, thick] (b3)--(bk2);
\draw[green, thick] (b3)--(bk1);
\draw[green, thick] (bk2)--(bk1);
\draw[blue, thick] (s1)--(b1);
\draw[blue, thick] (s1)--(b2);
\draw[blue, thick] (s1)--(b3);
\draw[blue, thick] (s1)--(bk2);
\draw[blue, thick] (s1)--(bk1);
\draw[blue, thick] (s2)--(b1);
\draw[blue, thick] (s2)--(b2);
\draw[blue, thick] (s2)--(b3);
\draw[blue, thick] (s2)--(bk2);
\draw[blue, thick] (s2)--(bk1);
\draw[blue, thick] (s3)--(b1);
\draw[blue, thick] (s3)--(b2);
\draw[blue, thick] (s3)--(b3);
\draw[blue, thick] (s3)--(bk2);
\draw[blue, thick] (s3)--(bk1);
\draw[thick] (-4.4, 3.70) ellipse [x radius=2.05, y radius=2.70];
\draw[thick] (2.5, 3.70) ellipse [x radius=2.05, y radius=2.70];
\node at (-4.4, 0.20) {$A$};
\node at (2.5, 0.20) {$B$};
\end{tikzpicture}
\caption{The graph illustrating $K_{2m+2} \nrightarrow (K_{1,3}, mK_2, S_3^+)$.}
\label{figure1.2a}
\end{center}
\end{figure}
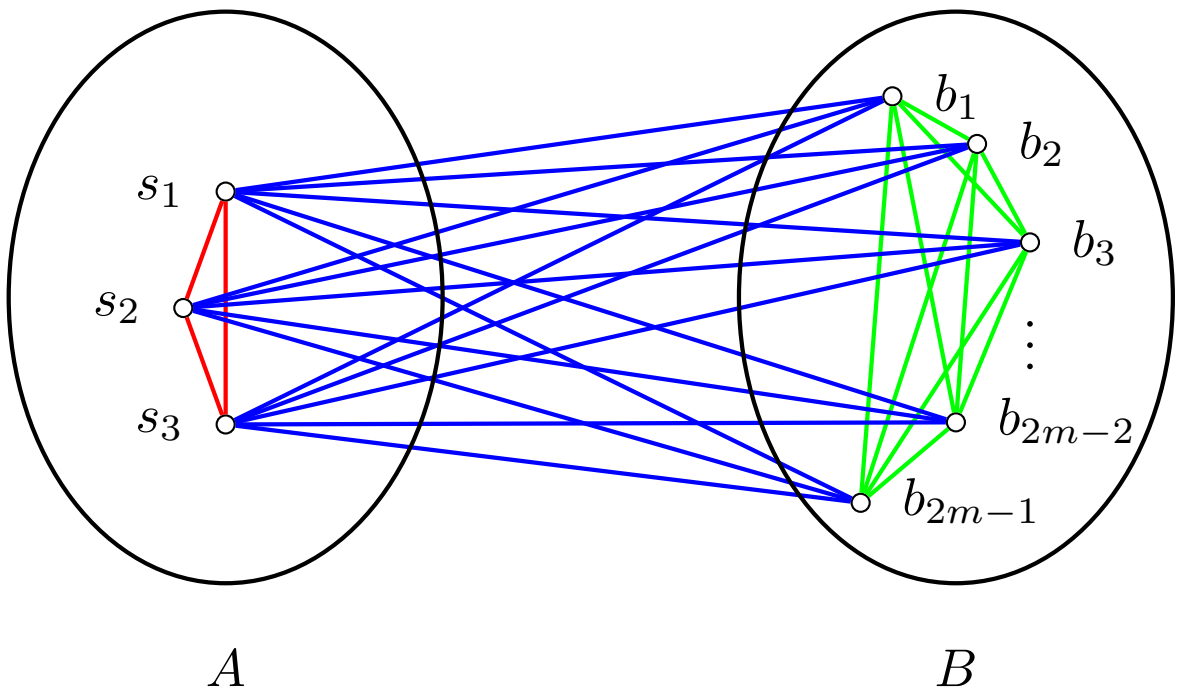

We first prove that $R(K_{1,3},mK_2,S_3^+)\ge 2m+3$  for each integer $m\ge 3$. We construct a red-blue-green edge-coloring of $K_{2m+2}$ such that $K_{2m+2}\nrightarrow (K_{1,3},mK_2,S_3^+)$ (See Figure \ref{figure1.2a}). We partition $V(K_{2m+2})$ into two disjoint subsets $A,B$  such that $A=\{s_1,s_2,s_3\}$ and $B=V(K_{2m+2})\setminus A$. Let all edges within $K_{2m+2}[A]$ be colored red. Since each vertex in $A$ has red degree $2$, the red-edge induced subgraph $G_R$ is $K_{1,3}$-free. Let all edges within $K_{2m+2}[B]$ be colored green. The green-edge induced subgraph $G_G$ is $K_{2m-1}$, whose maximum matching size is $m-1$, and hence $G_G$ is $2K_2$-free. Finally, let all edges between $A$ and $B$ be colored blue. The blue-edge induced subgraph $G_B$ is isomorphic to $K_{3,2m-1}$, which is triangle-free and hence $S_3^+$-free. This shows that the constructed red-blue-green coloring yields $K_{2m+2}\nrightarrow (K_{1,3},mK_2,S_3^+)$. It follows that $R(K_{1,3},mK_2,S_3^+)\ge 2m+3$ for each integer $m\ge 3$.

We next prove that $R(K_{1,3},mK_2,S_3^+)\le 2m+3$ for each integer $m\ge 3$. We consider an arbitrary red-blue-green edge-coloring of $K_{2m+3}$. We suppose that the coloring contains no red $K_{1,3}$, no green $mK_2$, and no blue $S_3^+$. Let $M$ be a maximum green matching, and let $s=|M|$. Since there is no green $mK_2$, we have $s\le m-1$. Set $U=V\setminus V(M)$. Then $|U|=2m+3-2s \ge 2m+3-2(m-1)=5$. By Lemma \ref{lem:2.4}, we have \(R(K_{1,3}, S_3^+) = 7\), so $|U|\le 6$. We note that $|U|=2m+3-2s$ is odd, so $|U|=5$, which gives $s=m-1$. Then $|V(M)|=2m+3-|U|=2m-2$. It follows that $K[U]$ is red-blue colored with no red $K_{1,3}$ and no blue $S_3^+$. By Lemma \ref{lem:2.5}, the red-edge induced subgraph $G_R[U]$ is isomorphic to $C_5$ or $K_3\cup K_2$. We divide the remaining part of the proof into two cases.

\begin{scase}\label{2:scase2.1a}
$G_R[U]$ is isomorphic to $C_5$.
\end{scase}

In this case, the blue induced subgraph $G_B[U]$ is also isomorphic to $C_5$, and every vertex in $U$ has two red neighbours and two blue neighbours in $U$.

\setcounter{claim}{0}
\begin{claim}\label{claim1d}
Every vertex $v\in V(M)$ has at least three blue neighbours in $U$.
\end{claim}
\begin{proof}
If a vertex $v\in V(M)$ has at least three red neighbours in $U$, then $v$ and three of its red neighbours in $U$ form a red $K_{1,3}$ centered at $v$, a contradiction. Hence $v$ has at most two red neighbours in $U$. Since $v$ is adjacent to all five vertices in $U$, it has at least three blue neighbours in $U$.
\end{proof}

We take a vertex $t\in V(M)$ and let $S$ be the set of blue neighbours of $t$ in $U$. Then $|S|\ge 3$. Since $G_B[U]$ is isomorphic to a 5-cycle, any three vertices of $S$ contain a blue edge, say $xy$. We choose $z\in S\setminus\{x,y\}$. Then $tx,ty,tz$ and $xy$ are all blue edges, which form a blue copy of $S_3^+$, a contradiction.

\begin{scase}\label{2:scase2.2a}
$G_R[U]$ is isomorphic to $K_3\cup K_2$.
\end{scase}

We partition $U$ into two sets $X$ and $Y$ with $|X|=2$ and $|Y|=3$ according to the structure of $G_R[U]$, where $X$ induces a red $K_2$ and $Y$ induces a red $K_3$. Since $G_R[U]$ contains only red edges inside $X$ and inside $Y$, all edges between $X$ and $Y$ are blue, so the blue induced subgraph $G_B[U]$ is isomorphic to $K_{2,3}$. Since there is no red $K_{1,3}$, every vertex in $Y$ has no red neighbor in $V(M)$, while each vertex in $X$ has at most one red neighbor in $V(M)$. Hence there are at most two red edges from $X$ to $V(M)$.

For every green edge $e=ab\in M$, at least one vertex of $e$ can be connected to $U$ by a non-green edge. Otherwise, we could replace $e$ to obtain a larger green matching. This contradicts the maximality of $M$. Hence at most $m-1$ vertices in $V(M)$ are adjacent to some vertex of $U$ via green edges, and at least $(2m-2)-(m-1)=m-1$ vertices are not adjacent to any vertex of $U$ via green edges. Since $m\ge 3$, there are at least two vertices, denoted $t_1,t_2$, such that $t_1$ and $t_2$ are adjacent only to vertices of $U$ by red or blue edges.

If there is a blue edge between $\{t_1,t_2\}$ and $X$, then together with the blue complete bipartite subgraph between $X$ and $Y$, it forms a blue triangle, hence a blue copy of $S_3^+$, a contradiction. Therefore, all edges from $\{t_1,t_2\}$ to $X$ are red. This gives four red edges between $\{t_1,t_2\}$ and $X$. However, we already know that there are at most two red edges from $X$ to $V(M)$, a contradiction.

It follows that $R(K_{1,3},mK_2,S_3^+)\le 2m+3$ for each integer $m\ge 3$. We conclude that $R(K_{1,3},mK_2,S_3^+)=2m+3$ for each integer $m\ge 3$. Together with Case 1, the theorem follows.
\qed

\stepcounter{casegroup}
\setcounter{case}{0}

\noindent \textbf{Proof of Theorem \ref{thm:1.2}.}
We divide the proof into two cases.

\begin{case}\label{3:case1a}
$m=1$.
\end{case}

We first prove that $R(K_{1,t},K_2,S_3^+)\ge 2t+1$ for each integer $t\ge 2$. We construct a red-blue-green edge-coloring of $K_{2t}$ such that $K_{2t}\nrightarrow (K_{1,t},K_2,S_3^+)$. We color all edges red or blue with no green edges. Since there are no green edges, there is no green copy of $K_2$. This red-blue coloring is exactly the construction given in Lemma \ref{lem:2.4}, which contains neither a red copy of $K_{1,t}$ nor a blue copy of $S_3^+$. This shows that the constructed red-blue-green coloring yields $K_{2t}\nrightarrow (K_{1,t},K_2,S_3^+)$. It follows that $R(K_{1,t},K_2,S_3^+)\ge 2t+1$ for each integer $t\ge 2$.

We next prove that $R(K_{1,t},K_2,S_3^+)\le 2t+1$ for each integer $t\ge 2$. We consider an arbitrary red-blue-green edge-coloring of $K_{2t+1}$. We assume that the coloring contains no red $K_{1,t}$, no green $K_2$, and no blue $S_3^+$. We divide the remaining part of the proof into two cases that might occur.

\begin{scase}\label{3:scase1.1a}
There exists at least one green edge.
\end{scase}

If there is a green edge, then this green edge yields a green copy of $K_2$, a contradiction.

\begin{scase}\label{3:scase1.2a}
There are no green edges.
\end{scase}

If there are no green edges, then all edges of $K_{2t+1}$ are colored red or blue. By Lemma \ref{lem:2.4}, $K_{2t+1}$ must contain a red copy of $K_{1,t}$ or a blue copy of $S_3^+$, a contradiction.

It follows that $R(K_{1,t},K_2,S_3^+)\le 2t+1$ for each integer $t\ge 2$. We conclude that $R(K_{1,t},K_2,S_3^+)=2t+1$ for each integer $t\ge 2$.
\qed

\begin{case}\label{3:case2a}
$m=2$.
\end{case}

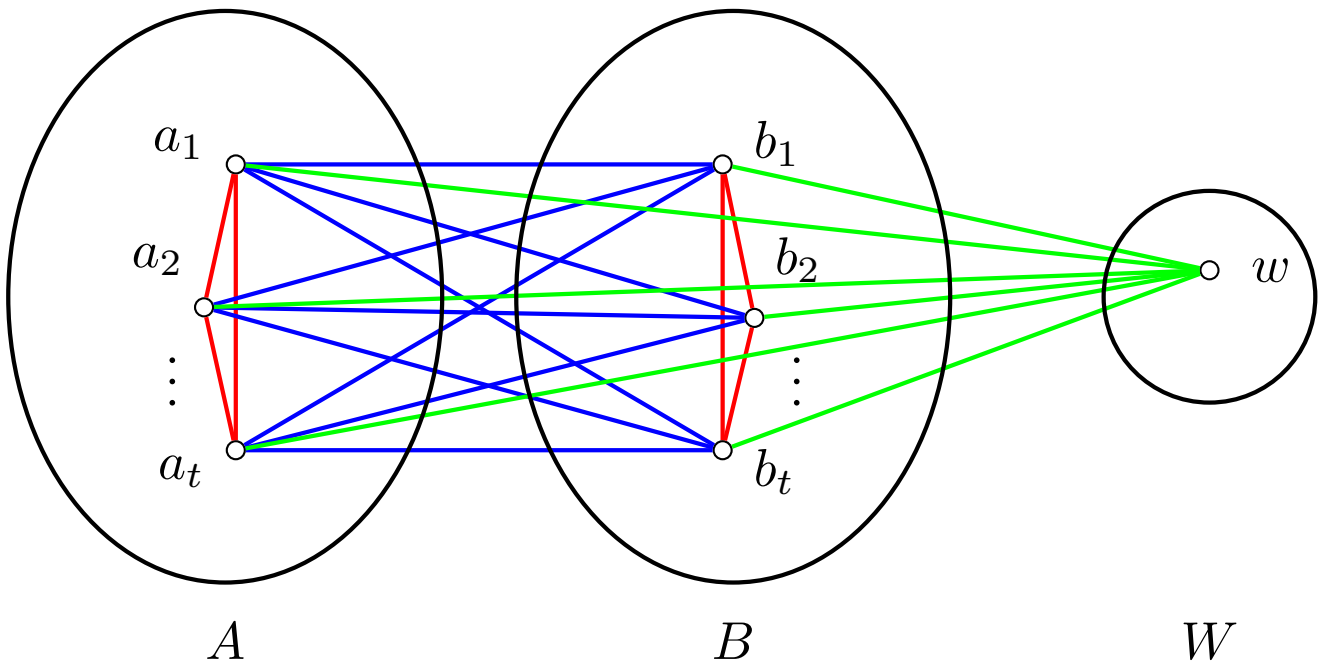
\begin{figure}[htbp]
\begin{center}
\begin{tikzpicture}[scale=0.7,font=\small]
\tikzset{whitevertex/.style={circle,draw,inner sep=1.2pt}}
\node[whitevertex] (a1) at (-5.2, 4.7) {};
\node[left] at (-5.3, 4.9) {$a_1$};
\node[whitevertex] (a2) at (-5.5, 3.35) {};
\node[left] at (-5.5, 3.8) {$a_2$};
\node[whitevertex] (a3) at (-5.2, 2.0) {};
\node[left] at (-5.3, 1.8) {$a_t$};\node at (-5.8, 2.8) {$\vdots$};
\node[whitevertex] (b1) at (-0.6, 4.7) {};
\node[right] at (-0.5, 4.9) {$b_1$};
\node[whitevertex] (b2) at (-0.3, 3.25) {};
\node[right] at (-0.3, 3.8) {$b_2$};
\node[whitevertex] (b3) at (-0.6, 2.0) {};
\node[right] at (-0.5, 1.8) {$b_t$};
\node at (0.1, 2.8) {$\vdots$};
\node[whitevertex] (w) at (4.0, 3.7) {};
\node[right] at (4.2, 3.7) {$w$};
\draw[red, thick] (a1)--(a2);
\draw[red, thick] (a1)--(a3);
\draw[red, thick] (a2)--(a3);
\draw[red, thick] (b1)--(b2);
\draw[red, thick] (b1)--(b3);
\draw[red, thick] (b2)--(b3);
\draw[blue, thick] (a1)--(b1);
\draw[blue, thick] (a1)--(b2);
\draw[blue, thick] (a1)--(b3);
\draw[blue, thick] (a2)--(b1);
\draw[blue, thick] (a2)--(b2);
\draw[blue, thick] (a2)--(b3);
\draw[blue, thick] (a3)--(b1);
\draw[blue, thick] (a3)--(b2);
\draw[blue, thick] (a3)--(b3);
\draw[green, thick] (w)--(a1);
\draw[green, thick] (w)--(a2);
\draw[green, thick] (w)--(a3);
\draw[green, thick] (w)--(b1);
\draw[green, thick] (w)--(b2);
\draw[green, thick] (w)--(b3);
\draw[thick] (-5.3, 3.45) ellipse [x radius=2.05, y radius=2.70];
\draw[thick] (-0.5, 3.45) ellipse [x radius=2.05, y radius=2.70];
\draw[thick] (4.0, 3.45) ellipse [x radius=1.0, y radius=1.0];
\node at (-5.3, 0.20) {$A$};
\node at (-0.5, 0.20) {$B$};
\node at (4.0, 0.20) {$W$};
\end{tikzpicture}
\caption{The graph illustrating $K_{2t+1} \nrightarrow (K_{1,t},2K_2,S_3^+)$.}
\label{figure1.3a}
\end{center}
\end{figure}

We first prove that $R(K_{1,t},2K_2,S_3^+)\ge 2t+2$ for each integer $t\ge 2$. We construct a red-blue-green edge-coloring of $K_{2t+1}$ such that $K_{2t+1}\nrightarrow (K_{1,t},2K_2,S_3^+)$ (See Figure \ref{figure1.3a}). We partition $V(K_{2t+1})$ into three disjoint subsets $A,B,W$ such that $|A|=|B|=t$ and $W=V(K_{2t+1})\setminus (A\cup B)$. Let all edges within $K_{2t+1}[A]$ and $K_{2t+1}[B]$ be colored red, and let all edges between $A$ and $B$ be colored blue. Since each vertex in $A$ and $B$ has red degree $t-1$, the red-edge induced subgraph $G_R$ is $K_{1,t}$-free. The blue-edge induced subgraph $G_B$ is isomorphic to $K_{t,t}$, which is triangle-free and hence $S_3^+$-free. Finally, let all edges incident to $W$ be colored green. The green-edge induced subgraph $G_G$ is a star with center $w\in W$, so its maximum matching size is $1$, which means $G_G$ is $2K_2$-free. This shows that the constructed red-blue-green coloring yields $K_{2t+1}\nrightarrow (K_{1,t},2K_2,S_3^+)$. It follows that $R(K_{1,t},2K_2,S_3^+)\ge 2t+2$ for each integer $t\ge 2$.

We next prove that $R(K_{1,t},2K_2,S_3^+)\le 2t+2$. We consider an arbitrary red-blue-green edge-coloring of $K_{2t+2}$. We assume that the coloring contains no red $K_{1,t}$, no green $2K_2$, and no blue $S_3^+$. We divide the remaining part of the proof into two cases that might occur.

\begin{scase}\label{3:scase2.1a}
There exists a vertex $v$ with red degree $d_R(v) \ge t$.
\end{scase}

If $d_R(v)\ge t$, then vertex $v$ together with its $t$ red neighbors forms a red copy of $K_{1,t}$, a contradiction.

\begin{scase}\label{3:scase2.2a}
Each vertex has red degree at most $t - 1$.
\end{scase}

Since there is no green $2K_2$, the green-edge induced subgraph has maximum matching size at most 1, which implies that all green edges share a common vertex $x_0$. Delete this vertex $x_0$, and let $U = V \setminus \{x_0\}$. We have $|U| = (2t+2) - 1 = 2t + 1$. There are no green edges remaining within $U$, so all edges inside $U$ are colored red or blue. By Lemma \ref{lem:2.4}, $U$ must contain a red copy of $K_{1,t}$ or a blue copy of $S_3^+$, a contradiction.

It follows that $R(K_{1,t},2K_2,S_3^+)\le 2t+2$ for each integer $t\ge 2$. We conclude that $R(K_{1,t},2K_2,S_3^+)=2t+2$ for each integer $t\ge 2$.
\qed

\stepcounter{casegroup}
\setcounter{case}{0}
\noindent \textbf{Proof of Theorem \ref{thm:1.3}.}
We first prove that $R(K_{1,t},mK_2,S_3^+)\ge \max\{2m+t,2t+m\}$ for each pair of integers $t\ge 2$, and $m\ge 1$.  We divide the proof from here on into two cases that might occur.

\begin{figure}[htbp]
\begin{center}
\begin{tikzpicture}[scale=0.7,font=\small]
\tikzset{whitevertex/.style={circle,draw,inner sep=1.2pt}}
\node[whitevertex] (a1) at (-4.8, 4.7) {};
\node[left] at (-5.0, 4.7) {$a_1$};
\node[whitevertex] (a2) at (-5.1, 3.4) {};
\node[left] at (-5.3, 3.4) {$a_2$};
\node[whitevertex] (at) at (-4.8, 2.1) {};
\node[left] at (-5.0, 2.1) {$a_t$};
\node at (-5.3, 2.9) {$\vdots$};
\node[whitevertex] (b1) at (-0.9, 4.9) {};
\node[right] at (-0.7, 4.9) {$b_1$};
\node[whitevertex] (b2) at (-0.1, 4.4) {};
\node[right] at (0.1, 4.4) {$b_2$};
\node[whitevertex] (b3) at (0.2, 3.7) {};
\node[right] at (0.4, 3.7) {$b_3$};
\node at (0.4, 3.1) {$\vdots$};
\node[whitevertex] (b4) at (-0.3, 2.3) {};
\node[right] at (-0.1, 2.3) {$b_{2m-2}$};
\node[whitevertex] (b5) at (-0.9, 1.8) {};
\node[right] at (-0.7, 1.8) {$b_{2m-1}$};
\draw[red, thick] (a1)--(a2);
\draw[red, thick] (a1)--(at);
\draw[red, thick] (a2)--(at);
\draw[green, thick] (b1)--(b2);
\draw[green, thick] (b1)--(b3);
\draw[green, thick] (b1)--(b4);
\draw[green, thick] (b1)--(b5);
\draw[green, thick] (b2)--(b3);
\draw[green, thick] (b2)--(b4);
\draw[green, thick] (b2)--(b5);
\draw[green, thick] (b3)--(b4);
\draw[green, thick] (b3)--(b5);
\draw[green, thick] (b4)--(b5);
\draw[blue, thick] (a1)--(b1);
\draw[blue, thick] (a1)--(b2);
\draw[blue, thick] (a1)--(b3);
\draw[blue, thick] (a1)--(b4);
\draw[blue, thick] (a1)--(b5);
\draw[blue, thick] (a2)--(b1);
\draw[blue, thick] (a2)--(b2);
\draw[blue, thick] (a2)--(b3);
\draw[blue, thick] (a2)--(b4);
\draw[blue, thick] (a2)--(b5);
\draw[blue, thick] (at)--(b1);
\draw[blue, thick] (at)--(b2);
\draw[blue, thick] (at)--(b3);
\draw[blue, thick] (at)--(b4);
\draw[blue, thick] (at)--(b5);
\draw[thick] (-4.9, 3.45) ellipse [x radius=2.05, y radius=2.70];
\draw[thick] (-0.35, 3.35) ellipse [x radius=2.05, y radius=2.70];
\node at (-4.9, 0.20) {$A$};
\node at (-0.35, 0.20) {$B$};
\end{tikzpicture}
\caption{The graph illustrating $K_{2m+t-1} \nrightarrow (K_{1,t},mK_2,S_3^+)$.}
\label{figure1.4a}
\end{center}
\end{figure}
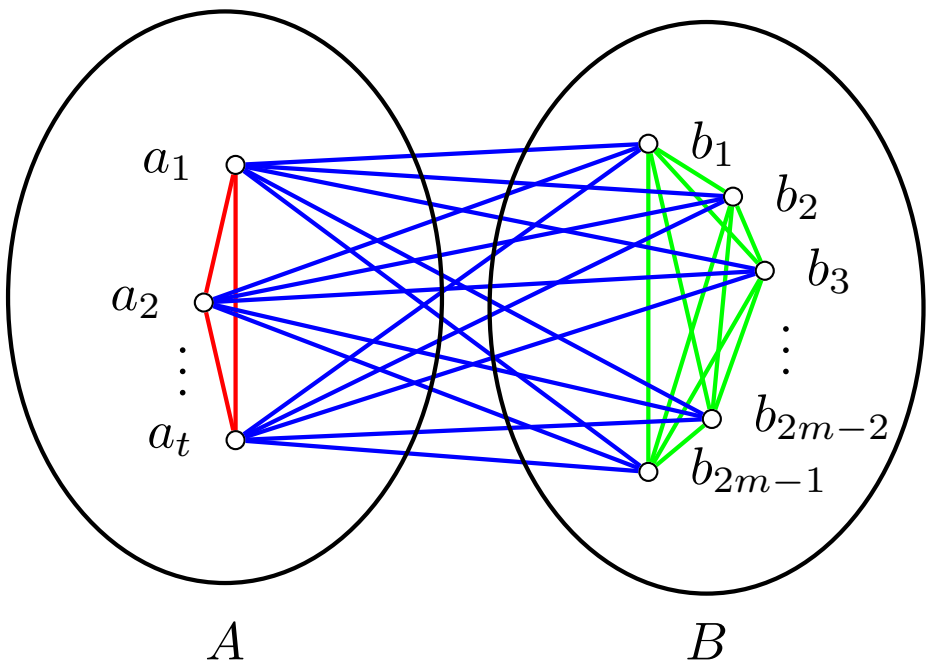

\begin{case}\label{4:case1a}
$2m + t \ge 2t + m$.
\end{case}
Since $2m+t \ge 2t+m$, we construct a red-blue-green edge-coloring of $K_{2m+t-1}$ such that $K_{2m+t-1}\nrightarrow (K_{1,t},mK_2,S_3^+)$. We partition $V(K_{2m+t-1})$ into two disjoint subsets $A$ and $B$ with $|A|=t$ and $|B|=2m-1$ (See Figure \ref{figure1.4a}). Let all edges within $K_{2m+t-1}[A]$  be colored red. Since each vertex in $A$ has red degree $t-1$, the red-edge induced subgraph $G_R$ is $K_{1,t}$-free. Let all edges within $K_{2m+t-1}[B]$ be colored green. The green-edge induced subgraph $G_G$ has maximum matching $m-1$, which implies that $G_G$ is $mK_2$-free. Let all edges between $A$ and $B$ be colored blue. Since the blue-edge induced subgraph $G_B$ is a bipartite graph, it does not contain triangles, and thus $G_B$ is $S_3^+$-free. Therefore, $K_{2m+t-1}\nrightarrow (K_{1,t},mK_2,S_3^+)$, which implies that $R(K_{1,t},mK_2,S_3^+)\ge 2m+t$.

\begin{figure}[htbp]
\begin{center}
\begin{tikzpicture}[scale=0.7,font=\small]
\tikzset{whitevertex/.style={circle,draw,inner sep=1.2pt}}
\node[whitevertex] (a1) at (-5.2, 4.6) {};
\node[left] at (-5.4, 4.6) {$a_1$};
\node[whitevertex] (a2) at (-5.5, 3.55) {};
\node[left] at (-5.7, 3.45) {$a_2$};
\node[whitevertex] (at) at (-5.2, 2.15) {};
\node[left] at (-5.3, 2.15) {$a_t$};
\node at (-5.7, 2.95) {$\vdots$};
\node[whitevertex] (b1) at (-0.6, 4.6) {};
\node[right] at (-0.8, 5.1) {$b_1$};
\node[whitevertex] (b2) at (-0.3, 3.55) {};
\node[right] at (-0.5, 4.05) {$b_2$};
\node[whitevertex] (bt) at (-0.6, 2.15) {};
\node[right] at (-0.8, 1.65) {$b_t$};
\node at (-0.1, 2.95) {$\vdots$};
\node[whitevertex] (c1) at (3.5, 4.9) {};
\node[right] at (3.7, 4.9) {$c_1$};
\node[whitevertex] (c2) at (4.4, 4.0) {};
\node[right] at (4.6, 4.0) {$c_2$};
\node[whitevertex] (cm) at (3.5, 1.7) {};
\node[right] at (3.7, 1.7) {$c_{m-1}$};
\node at (4.6, 3.1) {$\vdots$};
\draw[red, thick] (a1)--(a2);
\draw[red, thick] (a1)--(at);
\draw[red, thick] (a2)--(at);
\draw[red, thick] (b1)--(b2);
\draw[red, thick] (b1)--(bt);
\draw[red, thick] (b2)--(bt);
\draw[blue, thick] (a1)--(b1);
\draw[blue, thick] (a1)--(b2);
\draw[blue, thick] (a1)--(bt);
\draw[blue, thick] (a2)--(b1);
\draw[blue, thick] (a2)--(b2);
\draw[blue, thick] (a2)--(bt);
\draw[blue, thick] (at)--(b1);
\draw[blue, thick] (at)--(b2);
\draw[blue, thick] (at)--(bt);
\draw[green, thick] (c1)--(c2);
\draw[green, thick] (c1)--(cm);
\draw[green, thick] (c2)--(cm);
\draw[green, thick] (c1)--(a1);
\draw[green, thick] (c1)--(a2);
\draw[green, thick] (c1)--(at);
\draw[green, thick] (c1)--(b1);
\draw[green, thick] (c1)--(b2);
\draw[green, thick] (c1)--(bt);
\draw[green, thick] (c2)--(a1);
\draw[green, thick] (c2)--(a2);
\draw[green, thick] (c2)--(at);
\draw[green, thick] (c2)--(b1);
\draw[green, thick] (c2)--(b2);
\draw[green, thick] (c2)--(bt);
\draw[green, thick] (cm)--(a1);
\draw[green, thick] (cm)--(a2);
\draw[green, thick] (cm)--(at);
\draw[green, thick] (cm)--(b1);
\draw[green, thick] (cm)--(b2);
\draw[green, thick] (cm)--(bt);
\draw[thick] (-5.3, 3.45) ellipse [x radius=2.05, y radius=2.70];
\draw[thick] (-0.5, 3.45) ellipse [x radius=2.05, y radius=2.70];
\draw[thick] (3.9, 3.45) ellipse [x radius=2.05, y radius=2.70];
\node at (-5.3, 0.20) {$A$};
\node at (-0.5, 0.20) {$B$};
\node at (3.9, 0.20) {$C$};
\end{tikzpicture}
\caption{The graph illustrating $K_{2t+m-1} \nrightarrow (K_{1,t},mK_2,S_3^+)$.}
\label{figure1.5a}
\end{center}
\end{figure}
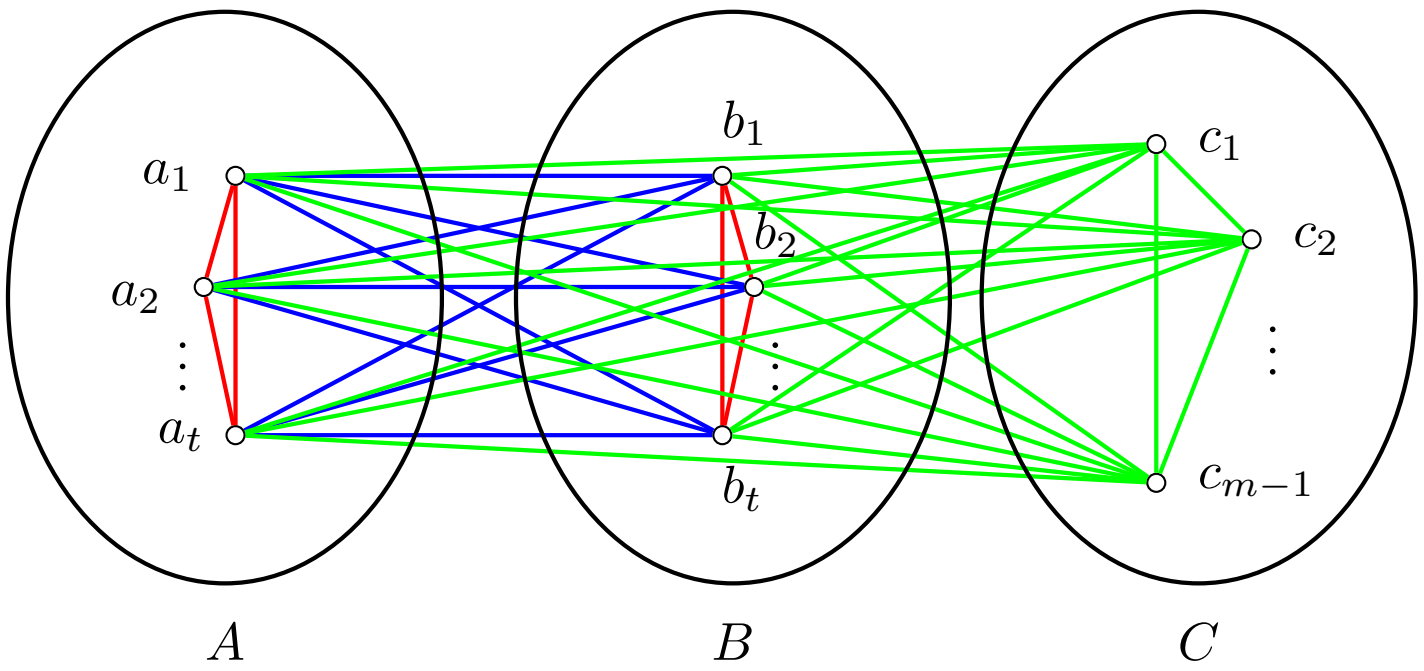

\begin{case}\label{4:case2a}
$2m + t < 2t + m$.
\end{case}
Since $2m+t < 2t+m$, we construct a red-blue-green edge-coloring of $K_{2t+m-1}$ such that $K_{2t+m-1}\nrightarrow (K_{1,t},mK_2,S_3^+)$. We partition $V(K_{2t+m-1})$ into three disjoint subsets $A,B,C$ with $|A|=|B|=t$ and $|C|=m-1$ (See Figure \ref{figure1.5a}). Then let all edges within $K_{2t+m-1}[A]$ and within $K_{2t+m-1}[B]$ be colored red. Since each vertex in $A$ and $B$ has red degree $t-1$, the red-edge induced subgraph $G_R$ is $K_{1,t}$-free. Let all edges between $A$ and $B$ be colored blue. Since the blue-edge induced subgraph $G_B$ is a bipartite graph, it does not contain triangles, and thus $G_B$ is $S_3^+$-free. Let all edges incident to $C$ be colored green. Since $|C|=m-1$, the maximum matching of the green-edge induced subgraph $G_G$ is at most $m-1$, which implies that $G_G$ is $mK_2$-free. Therefore, $K_{2t+m-1}\nrightarrow (K_{1,t},mK_2,S_3^+)$, which implies that $R(K_{1,t},mK_2,S_3^+)\ge 2t+m$.

We next prove that $R(K_{1,t},mK_2,S_3^+)\le 2m+2t-1$ for each pair of integers $t\ge 2$, and $m\ge 1$.
We set $G_1=K_{1,t}$ and $G_3=S_3^+$.
By Lemma \ref{lem:2.2}, we conclude that
$R(G_1,mK_2,G_3)\le m+R(G_1,G_3)-2$.
By Lemma \ref{lem:2.4}, we conclude that
$R(K_{1,t},mK_2,S_3^+)\le m+(2t+1)-2=2m+2t-1$.
It follows that $R(K_{1,t},mK_2,S_3^+)\le 2m+2t-1$ for each pair of integer $t\ge 2$ and $m\ge 1$.We conclude that
$\max\{2m+t,\,2t+m\}\le R(K_{1,t},mK_2,S_3^+)\le 2m+2t-1$
for each pair of integers $t\ge 2$, and $m\ge 1$.
\qed

\section{Conclusions and final remarks}
In this paper, we investigated the three-color Ramsey numbers involving stars, matchings, and the pendant triangle \(S_3^+\). We established the exact values of \(R(K_{1,2},mK_2,S_3^+)\) and \(R(K_{1,3},mK_2,S_3^+)\) for all \(m\ge 2\), as well as \(R(K_{1,t},mK_2,S_3^+)\) for arbitrary \(t\ge 2\) when \(m=1,2\). Furthermore, we derived unified lower and upper bounds that held for each pair of integers \(t\ge 2\) and \(m\ge 1\), given by \(\max\{2m+t,2t+m\}\le R(K_{1,t},mK_2,S_3^+)\le 2m+2t-1\). These proposed bounds were sharp for \(m=1,2\), which coincided with the exact values independently proven in this paper. Nevertheless, for \(m\ge 3\), the exact values of \(R(K_{1,t},mK_2,S_3^+)\) remain undetermined. A natural and challenging open problem is to narrow the gap between the established lower and upper bounds, and further obtain the precise three-color Ramsey numbers for arbitrary matching numbers.

\section*{Data availability}
No data was used for the research described in the paper.

\section*{Declaration of conflicts of interest}
The authors declare that there are no known competing financial interests or personal relationships that could have appeared to influence the work reported in the paper.


\begin{thebibliography}{99}

\bibitem{Bollobas}
B. Bollob\'as, Extremal Graph Theory, Academic Press, London, 1978.

\bibitem{Bondy}
J.A. Bondy, U.S.R. Murty, Graph theory, Springer, New York, 2008.

\bibitem{Boza}
L. Boza, New Upper Bounds for the Classical Ramsey Numbers $R(4,4,4)$, $R(3,4,5)$ and $R(3,3,6)$, \textit{arXiv:2603.10851} (2026).

\bibitem{Burr}
S.A. Burr, Determining generalized Ramsey numbers is NP-hard, \textit{Ars Combin.} 17 (1984) 21--25.

\bibitem{BurrRoberts}
S.A. Burr, J.A. Roberts, On Ramsey numbers for stars, \textit{Utilitas Math.} 4 (1973) 217--220.

\bibitem{Cheng}
S.N. Cheng, Z.W. Guo, Three (two-color) Ramsey numbers for paths, matchings and the pendant triangle, \textit{Discrete Appl. Math.} 395 (2026) 518--524.

\bibitem{CockayneLorimer}
E.J. Cockayne, P.J. Lorimer, On Ramsey graph numbers for stars and stripes, \textit{Canadian Math. Bull.} 18 (1975) 31--34.

\bibitem{ErdosSzekeres}
P. Erd\H{o}s, G. Szekeres, A combinatorial problem in geometry, \textit{Compositio Math.} 2 (1935) 463--470.

\bibitem{FaudreeLawrence}
R.J. Faudree, S.L. Lawrence, T.D. Parsons, R.H. Schelp, Path-cycle Ramsey numbers, \textit{Discrete Math.} 10 (1974) 269--277.

\bibitem{FaudreeSchelp}
R.J. Faudree, R.H. Schelp, All Ramsey numbers for cycles in graphs, \textit{Discrete Math.} 8 (1974) 313--329.

\bibitem{GerencersGyarfas}
L. Gerencs\'er, A. Gy\'arf\'as, On Ramsey-Type Problems, \textit{Ann. Univ. Sci. Budapest. E\"otv\"os Sect. Math.} 10 (1967) 167--170.

\bibitem{GuoVolkmann}
Y. Guo, L. Volkmann, Tree-Ramsey numbers, \textit{Australasian J. Combin.} 11 (1995) 169--175.

\bibitem{HeLiDong}
C.X. He, Y.S. Li, L. Dong, Three-Color Ramsey Numbers of \(K_n\) Dropping an Edge, \textit{Graphs Combin.} 28 (2012) 663--669.

\bibitem{Lawrence}
S.L. Lawrence, Cycle-Star Ramsey Numbers, \textit{Notices Amer. Math. Soc.} 20 (1973) Abstract A-420.

\bibitem{LinPeng}
Q.Z. Lin, X. Peng, Large Book-Cycle Ramsey Numbers, preprint, \textit{arXiv:1909.13533} (2019).

\bibitem{LiuZhang}
M. Liu, X.M. Zhang, Some 3-color Ramsey numbers $R(C_4,C_4,K_{1,n})$ for small $n$, \textit{Adv. Appl. Math.} 8 (2019) 1870--1879.

\bibitem{Maherani}
L. Maherani, G.R. Omidi, G. Raeisi, M. Shahsiah, On three-color Ramsey number of paths, \textit{Graphs Combin.} 31 (2015) 2299--2308.

\bibitem{Mantel}
W. Mantel, Problem 28, \textit{Wiskundige Opgaven}, 10(1) (1907), 60--61.

\bibitem{Parsons}
T.D. Parsons, Ramsey graphs and block designs, \textit{J. Combin. Theory Ser. A} 20 (1976), 12--19.

\bibitem{Radziszowski}
S.P. Radziszowski, Small Ramsey numbers, \textit{Electron. J. Combin.} Dynamic Survey DS1 (1996).

\bibitem{RadziszowskiXia}
S.P. Radziszowski, I. Xia, Paths, cycles and wheels without antitriangles, \textit{Australasian J. Combin.} 9 (1994) 221--232.

\bibitem{Ramsey}
F.P. Ramsey, On a problem of formal logic, \textit{Proc. London. Math. Soc.} 30 (1930) 264--286.

\bibitem{Rosta}
V. Rosta, On a Ramsey Type Problem of J.A. Bondy and P. Erd\H{o}s, I \& II, \textit{J. Combin. Theory Ser. B} 15 (1973) 94--120.

\bibitem{ZhangChenCheng}
X.M. Zhang, Y.J. Chen, T.C. Edwin Cheng, On three color Ramsey number $R(C_4,C_4,K_{1,n})$, \textit{Discrete Math.} 342 (2019) 285--291.

\bibitem{ZhangZhangChen}
F. Zhang, Y. Zhang, Y. Chen, On three-color Ramsey numbers $R(C_4,K_{1,m},P_n)$, \textit{Finite Fields Appl.} 55 (2019) 97--108.



\end{thebibliography}
\end{document}